\documentclass[12pt]{amsart}

\usepackage[utf8]{inputenc}
\usepackage[T1]{fontenc}
\usepackage{lmodern}
\usepackage{float}

\usepackage[a4paper, margin=2cm]{geometry}
\usepackage{ragged2e}
\usepackage[pagebackref, hidelinks]{hyperref}
\hypersetup{colorlinks=true}

\usepackage{amsthm, amscd, amssymb}
\usepackage{soul}

\usepackage[all]{xy}
\usepackage{mathtools} 

\usepackage{comment}
\usepackage{xcolor}
\usepackage{enumitem}
\usepackage{cleveref}

\theoremstyle{plain}
    \newtheorem{theorem}{Theorem}[section]
    \newtheorem{corollary}[theorem]{Corollary}
    \newtheorem{lemma}[theorem]{Lemma}
    
\theoremstyle{definition}
    \newtheorem{definition}[theorem]{Definition}
    
\theoremstyle{remark}
    \newtheorem{remark}[theorem]{Remark}
    \newtheorem{example}[theorem]{Example}

\newcommand{\demph}[1]{\underline{\emph{{#1}}}}

\newcommand{\Ecf}[1]{\ensuremath{\lfloor\,{#1}\,\rfloor}}

\newcommand{\N}{\mathbb{N}}
\newcommand{\Z}{\mathbb{Z}}
\newcommand{\Q}{\mathbb{Q}}
\newcommand{\R}{\mathbb{R}}
\newcommand{\C}{\mathbb{C}}
\newcommand{\K}{\mathbb{K}}

\newcommand{\QA}{\mathbb{H}}

\newcommand{\ii}{i}

\newcommand{\Proj}{\mathbf{P}}
\newcommand{\Sph}{\mathbf{S}}
\newcommand{\Hyp}{\mathbf{H}}

\newcommand{\Id}{\mathbf{1}}
\newcommand{\dH}{\mathbf{d}}

\newcommand{\Al}{\mathcal{A}}

\newcommand{\OO}{\mathcal{O}}

\DeclareMathOperator{\Hom}{Hom}

\DeclareMathOperator{\Card}{Card}
\DeclareMathOperator{\Isom}{Isom}
\DeclareMathOperator{\Mat}{M}

\DeclareMathOperator{\SL}{SL}

\DeclareMathOperator{\PSL}{PSL}

\DeclareMathOperator{\Tr}{Tr}
\DeclareMathOperator{\Nr}{Nr}

\DeclareMathOperator{\len}{len}

\DeclareMathOperator{\fac}{fac}

\title{Transcendence of simple geodesics \\ in arithmetic hyperbolic surfaces}

\author{Fran\c{c}ois Maucourant}
\address{Universit\'e Rennes, IRMAR UMR 6625, Campus de Beaulieu 35042 Rennes cedex - France}
\email{francois.maucourant@univ-rennes.fr}

\author{Christopher-Lloyd Simon}
\address{Universit\'e Rennes, IRMAR UMR 6625, Campus de Beaulieu 35042 Rennes cedex - France}
\email{christopher-lloyd.simon31@unv-rennes.fr}

\begin{document}

\begin{abstract}
Consider an arithmetic Fuchsian group $\Gamma\subset \operatorname{PSL}_2(\overline{\mathbb{Q}})$, and a geodesic ray in the hyperbolic surface $\Gamma \backslash \mathbf{H}^2$ without self-intersections and not asymptotic to a periodic geodesic. We show that any lift of this geodesic ray to the hyperbolic plane has a transcendental endpoint.
\end{abstract}

\maketitle


\section{Introduction}

\subsection{History and motivation}

\subsubsection{Bounded continued fractions with long-repetitions.}

Every irrational real \(\xi \in \R\cap (0,1)\) has a unique Euclidean continued fraction expansion $X\in (\N_{>0})^{\N_{>0}}$
\begin{equation*}
\xi =
\Ecf{0;X_1,X_2\dots}=\tfrac{1}{X_1+\tfrac{1}{X_2+\dots}} 
\end{equation*}
The sequence $X$ is pre-periodic if and only if $\xi$ is quadratic.
A longstanding conjecture going back to Khintchine (see \cite[§4]{Shallit_Reals-bounded-partial-quotients:survey_1992}) states that if $X$ is bounded then $\xi$ is quadratic or transcendental.
Let us recall (Definition \ref{def:long-repetitions}) that over an alphabet $\Al$, a sequence $(X_n)_n\in \Al^\N$ has \emph{long-repetitions} when for some $\varepsilon>0$, there is an increasing sequence of times $t_n\in \N$ such that the prefix $X_0\dots X_{t_n}$ contains two disjoint occurrences of a word $U_n\in \Al^\star$ of length $\len(U_n)> \varepsilon t_n$. 
The best result in the direction of Khintchine's conjecture, due to Adamczewski and Bugeaud \cite[Theorem 1]{Bugeaud_Automatic-continued-fractions-transcendental-quadratic_2013}, implies that if $X$ is bounded and has long-repetitions then $\xi=\Ecf{0;X_1,\dots}$ is quadratic or transcendental.
The reason is that such a $\xi$ admits too good approximations by quadratic irrationals, and the proof relies on an intricate application of the Schmidt subspace Theorem.

One particular instance where this applies, initially due to Davis \cite{Davis-transcendental-Sturmian_1989} (see also \cite{ADQZ_transcendance-sturmian_2001}), is the case where the continued fraction expansion is a Sturmian sequence. 
It turns out that the numbers with continued fractions correspond to endpoints of simple non-closed geodesics on a hyperbolic one-punctured torus (see \cite{Series_Geo-Markov-Num_1985}). 
This naturally leads to search topological or geometrical constraints on geodesic rays that would ensure transcendence of their endpoints.

\subsubsection{Simple geodesics in finite modular covers.}

Continued fraction expansions of positive reals are revealed by the action of the modular group $\PSL_2(\Z)$ by linear fractional transformations on the real projective line $\R\Proj^1$.
This extends to its action by isometries of the hyperbolic plane $\Hyp^2=\{z\in \C\colon \Im(z)>0\}$ with boundary $\partial \Hyp^2=\R\Proj^1$. 
Now $\xi\in \R\Proj^1$ corresponds to the end of geodesic rays in the modular orbifold $\PSL_2(\Z)\backslash \Hyp^2$.
The long-repetitions of $X$ correspond to the fact that the geodesic ray shadows periodic geodesics too often.

This point of view enabled \cite{CLS_transcendence-simple-geodesics-finite-modular-covers_2026} to show that given a real $\xi \in \R$, if there exists a point $o\in \Hyp^2$ and a finite index subgroup $\Gamma \subset \PSL_2(\Z)$ such that the geodesic ray $[o,\xi)$ projects to a geodesic ray in $\Gamma\backslash \Hyp^2$ that is \emph{simple} (no self-intersections), then $\xi$ must be rational or quadratic or transcendental. The point is that simplicity of the geodesic ray $[o,\xi) \bmod{\Gamma}$ implies that $X\in \N^\N$ is bounded and has subaffine factor complexity, which in turn implies long-repetitions.

One may note that the work of 
\cite{Bugeaud-Hubert-Schmidt_transcendence-Rosen_2013} and 
\cite{Hubert-Schmidt_diophantine-approx-Veech-surf_2012} also relates the diophantine approximation of continued fractions to geodesics in translation surfaces of arithmetic type.

\subsection{Main results}

We generalise both motivational results to cocompact arithmetic Fuchsian groups.
Consider a cocompact arithmetic group $\Gamma\subset \PSL_2(\R)$ embedded so that its elements have algebraic matrix coefficients, namely $\Gamma\subset \PSL_2(\overline{\Q})$. Denote $\Sigma=\Gamma \backslash \Hyp^2$ the associated compact hyperbolic surface.

\subsubsection{Transcendence of quasi-geodesics with long-repetitions.}

In the more general context of cocompact arithmetic Fuchsian groups, the rigid theory of continued fractions is not developed and versatile enough for our purposes, so we work with the more flexible notion of quasi-geodesic in hyperbolic groups. 
Our first main Theorem \ref{thm:transcendence-quasi-geodesics-long-repetitions-arithmetic-cocompact-Fuschsian} generalizes the transcendence of bounded continued fractions with long-repetitions.

  \begin{theorem}[transcendence of quasi-geodesics with long-repetitions]
    \label{Intro_thm:transcendence-quasi-geodesics-long-repetitions-arithmetic-cocompact-Fuschsian}
    Consider a quasi-geodesic ray with limit $\xi\in \partial \Gamma \subset \R \sqcup \{\infty\}$.
    If it has long-repetitions, then we have the dichotomy:
    \begin{itemize}[noitemsep]
        \item $\xi$ is a fixed point of a hyperbolic matrix $\gamma \in \Gamma$
        \item $\xi$ is transcendental (in particular $\xi \neq \infty$).
    \end{itemize}
\end{theorem}

Our proof is guided by that of \cite[Theorem 1]{Bugeaud_Automatic-continued-fractions-transcendental-quadratic_2013}, except that we apply the Schmidt theorem over a number field.
It turns out that our Fuchsian group theoretic perspective leads to a conceptual understanding and simplification of the (sometimes miraculous and convoluted) computations in the \cite[proof of Theorem 1]{Bugeaud_Automatic-continued-fractions-transcendental-quadratic_2013}.

There are two places where the arithmetic assumption on $\Gamma$ is crucial: first we must control the height of the matrices along a quasi-geodesic (Corollary \ref{cor:height-quasi-geodesic}), second we must have a uniform bound for the entries of the matrices above all other embeddings of the invariant trace field.

\begin{remark}[Generalizations to all arithmetic Kleinian groups]
    Theorem \ref{Intro_thm:transcendence-quasi-geodesics-long-repetitions-arithmetic-cocompact-Fuschsian} and its proof immediately generalise to cocompact arithmetic Kleinian groups.
\end{remark}

\subsubsection{Transcendence of simple geodesics}

A geodesic ray in $\Sigma$ defines a cutting sequence with respect to a Dirichlet fundamental whose sequence of prefixes yields a quasi-geodesic in $\Gamma$. 
If the geodesic is simple, then the cutting which has subaffine factor complexity: this fact is well known and follows from \cite{Lopez-Narbel_Lamination-languages_2013, Lopez-Narbel_non-orientable-lamination_2015}; but since our coding is slightly different, we provide a complete proof (Theorem \ref{thm:simple-geodesic-subaffine-complexity}).
This implies that the sequence of transitions of this quasi-geodesic has long-repetitions.
We thus deduce our second main Theorem \ref{Intro_thm:transcendence-geodesics-arithmetic-cocompact-Fuschsian}, which was the initial motivation at the source of this work (see \cite[Conjecture A.1]{Schmieding-Simon_hexponential_2024}).

\begin{theorem}[transcendence of simple geodesics]
    \label{Intro_thm:transcendence-geodesics-arithmetic-cocompact-Fuschsian}
    If a geodesic ray in the surface $\Gamma \backslash \Hyp^2$ is simple but not asymptotic to a closed geodesic, then for any lift to $\Hyp^2$, its endpoint $\xi \in \R\sqcup\{\infty\}=\partial \Hyp^2$ is transcendental. 
\end{theorem}

\subsection*{Outline of the paper}

In Section \ref{sec:hyperbolic-geometry}, we introduce the geometric preliminaries about the hyperbolic space $\Hyp^2$ and quasi-geodesics. Subsection \ref{subsec:quasi-geodesics-long-repetitions} introduces the notion of quasi-geodesics with long-repetitions discusses some of their properties.

In Section \ref{sec:arithmetic-Fuchsian-groups}, we define arithmetic Fuchsian groups from quaternion algebras, and relate the height of an integer quaternion unit and the displacement distance for its action on $\Hyp^2$: this enables us to show that heights are almost multiplicative along quasi-geodesics (Corollary \ref{cor:height-quasi-geodesic}).

In Section \ref{sec:stammering-quasi-geodesic-transcend}, we prove Theorem \ref{thm:transcendence-quasi-geodesics-long-repetitions-arithmetic-cocompact-Fuschsian} using the Schmidt subspace Theorem.

In Section \ref{sec:simple-subaffine-complexity}, we show that the cutting sequence of a simple geodesic ray yields a quasi-geodesic with at most linear factor complexity, which enables to complete the proof of Theorem \ref{Intro_thm:transcendence-geodesics-arithmetic-cocompact-Fuschsian}.

\subsection*{Acknowledgments}
We thank all participants in the work group on \href{https://christopherlloyd.github.io/works/expository/2026-01-01_Approximation_Diophantienne.pdf}{Diophantine Approximation} that we organized at IRMAR in 2026; and once again Sébastien Gouezel, Vincent Guirardel, Berthold Wiest for discussions related to this work. 

While completing this work, we were supported by the \href{https://perso.univ-rennes1.fr/serge.cantat/ERCGroupsOfAlgebraicTransformations.html}{ERC GOAT 101053021}.

The authors did not use artificial intelligence for this work, except for bibliographical searches.

\newpage

\section{Geometric preliminaries}
\label{sec:hyperbolic-geometry}

\subsection{Hyperbolic plane}

We denote by $(\Hyp^{2}, \dH)$ the real algebraic hyperbolic plane and will work with the upper-half-plane model $\Hyp^2=\{z \in \C \colon \Im(z)>0\}$ with boundary $\partial \Hyp^2 = \R\sqcup\{\infty\}$.
Its group of orientation preserving isometries is $\PSL_2(\R)$, acting on $\Hyp^2\sqcup \partial \Hyp^2=\{z \in \C \colon \Im(z)\ge 0\}\sqcup\{\infty\}$ by homographies
\begin{equation*}
    \gamma = \pm
    \begin{psmallmatrix} a & b \\ c & d \end{psmallmatrix} \in \PSL_2(\R),
    \quad
    z\in \{z \in \C \colon \Im(z)\ge 0\},
    \qquad
    \gamma \cdot z = \tfrac{az+b}{cz+d}
\end{equation*}
Such an isometry $\gamma \in \PSL_2(\R)$ displaces the point $\ii=\exp(2i\pi/4) \in \Hyp^{2}$ by a distance $\dH(\gamma \ii,\ii)$ related to its quadratic norm by:
\begin{equation}
\label{eq:norm_and_distance}
\| \gamma \|^2=2 \cosh \dH(\ii, \gamma \cdot \ii)
\quad \mathrm{where} \quad
\left\| \gamma \right\|=\sqrt{a^2+b^2+c^2+d^2}
\end{equation}

The \demph{Gromov product} of two points $x,x' \in \Hyp^2$ with respect to a base-point $o\in \Hyp^2$ is:
\begin{equation*}
  (x \mid x')_o =\tfrac{1}{2} \left( \dH(o,x)+\dH(o,x')-\dH(x,x') \right)
\end{equation*}
The Gromov product extends continuously to the boundary: if $x,x'\colon \N\to \Hyp^2$ are geodesic rays leaving $o$ in the directions $v,v'\in \Sph^1_o\Hyp^2$ and converging to boundary points $\xi,\xi'\in \partial \Hyp^2$ then
\begin{equation*}
    (\xi \mid \xi')_o= \lim_{n,n'\to \infty} \tfrac{1}{2} \left( \dH(o,x_n)+\dH(o,x'_{n'})-\dH(x_n,x'_{n'}) \right)
\end{equation*}
and the \demph{visual distance from $o$ on $\partial \Hyp^2$} defined by
\begin{equation} \label{eq:visualdistance}
    d_o(\xi,\xi')=\exp\left(-(\xi,\xi')_o\right)
\end{equation}
pulls back on the unit tangent bundle to $d_o(\xi,\xi')=\sin \left(\frac{1}{2} \angle{\Vec{o\xi}, \Vec{o\xi'}}\right)$ (see \textcolor{red}{  \cite{Bourdon_cross-ratio-CAT-1_1996} or \cite{Das-Simmons-Urbanski_gromov-hyperbolic-spaces_2017} }).
If one restricts to a compact interval of the boundary avoiding $\infty$ such as $[-2,2]\subset \R\subset \R\sqcup\{\infty\}$, any visual distance is Lipschitz equivalent to the affine distance given by the absolute value.
 
\subsection{Quasi-isometries and quasi-geodesics}

Let us recall the notions of quasi-isometries and quasi-geodesic rays and some of their properties. 
See \cite{Ghys-Harpe_groupes-hyperboliques-gromov_1990} for more on these notions. 

\begin{definition}[quasi-geodesics]
For constants $(K_1, K_0)\in \R_{\ge 1} \times \R_{\ge 0}$, a function between two metric spaces $\phi \colon (S, d_S)\to (T, d_T)$ is a $(K_1,K_0)$-quasi-isometry when for every $s,s'\in S$ we have
\begin{equation*}
(1/K_1) \cdot d_S(s,s')-K_0 
\le 
d_T(\phi(s), \phi(s'))
\le
K_1 \cdot d_S(s,s')+K_0
\end{equation*}
When $(S,d_S)$ is a closed interval of $\Z$ or $\R$ (respectively of the form $[m,n]$, $[m,+\infty]$, $[-\infty,+\infty]$), we say that $\phi$ is a $(K_1, K_0)$-quasi-geodesic (segment, ray, geodesic) of $(T,d_T)$. 
\end{definition}

On a group $\Gamma$, a symmetric generating set $\Al$ defines a word metric $d_\Al\colon \Gamma\times \Gamma\to \N$, and when a group is finitely generated any two word metrics with respect to finite symmetric generating sets are quasi-isometric.
Note that a lattice in $\Isom(\Hyp^2)$ is finitely generated.
If it is furthermore cocompact, then we have the following \cite[Theorem 1]{Cannon_cocompact-discrete-hyperbolic-groups_1984}.

\begin{theorem}[cocompact lattices in $\Isom^+(\Hyp^2)$ are quasi-isometric to $\Hyp^2$]
\label{thm:quasi-isometry-cocompact-lattices}
Let $\Gamma\subset \Isom^+(\Hyp^2)$ be a cocompact lattice, choose a finite symmetric generating set $\Al\subset \Gamma$, and a a base point $o\in \Hyp^{2}$. 
The orbit map $\Gamma \ni \gamma \mapsto \gamma \cdot o \in \Hyp^{2}$ is a quasi-isometry $(\Gamma, d_\Al) \to (\Hyp^{2} , d_{\Hyp^2})$. 
\end{theorem}

From now on, $\Gamma$ is a cocompact lattice of $\Isom^+(\Hyp^2)$.
It follows that such an orbit map sends quasi-geodesic rays $\gamma \colon \N\to \Gamma^\N$ to quasi-geodesic rays $x \colon \N \to \Hyp^2$ by $x_n=\gamma_n\cdot o$.

A quasi-geodesic ray $x\colon \N \to \Hyp^{2}$ has a limit point in the boundary $\xi \in \partial \Hyp^{2}=\R\sqcup \{\infty\}$. 

\begin{lemma}[quasi-geodesic rays with far common points have close ends]
\label{lem:close-quasi-geodesic-endpoints}
For $(K_1, K_0)\in \R_{\ge 1}\times \R_{\ge 0}$, and $o\in \Hyp^{2}$, there exists constants $C,N_0\in \R_{>0}$ with the following property. 

Consider two $(K_1, K_0)$-quasi-geodesic rays $x,x'\colon \N \to \Hyp^{2}$ starting at $x_0=x'_0= \ii \in \Hyp^{2}$ with endpoints $\xi,\xi'\in\partial \Hyp^{2}$.
Assume that $\xi \in [-1,1]$. 
If for some $N\geq N_0$ we have $x_N=x'_N$, then $\xi' \in [-2,2]$ and
\begin{equation*}
    \lvert \xi-\xi' \rvert  \le C \exp \left(-\dH(x_0,x_N) \right)
\end{equation*}
\end{lemma}

\begin{proof}
Consider the (uniquely defined) geodesic rays $\Bar{x},\Bar{x}' \colon \N \to \Hyp^{2}$ from $\ii$ to $\xi, \xi'$. 
By \cite[Théorème 25]{Ghys-Harpe_groupes-hyperboliques-gromov_1990}, denoting $H\dH$ the Hausdorff distance between closed subsets in $\Hyp^{2}$, there exists a constant
$D=D(K_1, K_0)$ such that
\[
H\dH(x,\Bar{x})\le D
\qquad
H\dH(x',\Bar{x}')\le D.
\]
In particular, the points $x_n=x'_n$ have projections on $\Bar{x}, \Bar{x}'$ at points $\Bar{x}(m_n), \Bar{x}'(m_n')$ such that
\begin{equation*}
    \dH(x_0, \Bar{x}(m_n)) \ge 
    \dH(x_0, x_n)-D,
    \quad 
    \dH(x_0, \Bar{x}'(m_n')) \ge 
    \dH(x_0, x_n)-D,
    \qquad
    \dH(\Bar{x}(m_n), \Bar{x}'(m_n')<2D
\end{equation*}
thus we have 
\begin{equation*}
(\Bar{x}_{m_n} \mid x'_{m_n})_o \ge \tfrac{1}{2}(2\dH(x_0,x_n)-2D-2D) = 
\dH(x_0,x_n)-2D.
\end{equation*}
Since $\Bar{x}, \Bar{x}'$ are geodesic rays from $o$ to $\xi, \xi$ we have $(\xi \mid \xi')_o =
(\Bar{x}_{m_n} \mid x'_{m_n})_o$ so
\begin{equation*}
(\xi \mid \xi')_o 
\ge \dH(x_0,x_n)-2D
\end{equation*}
hence by Equation \eqref{eq:visualdistance}:
\begin{equation*}
d_o(\xi,\xi')\leq e^{2D} e^{-\dH(x_0,x_N)}
.
\end{equation*}

On the compact interval $[-2,2]$, the absolute value distance is Lipschiz equivalent to the visual distance:
there is $L>0$ such that if $(\eta,\eta') \in [-2,2]$ then $\tfrac{1}{L}d_o(\eta,\eta') \le \lvert \eta-\eta' \rvert \leq L d_o(\eta,\eta')$.
Thus for every integer $N$ greater than $N_0 = \lceil K_1(\log(L)+2D+K_0) \rceil$ we have $$\dH(x_0,x_N)\geq \tfrac{1}{K_1}N_0-K_0\ge \log(L)+2D$$ so $d_o(\xi,\xi')\leq 1/L$ hence $\xi'\in [-2,2]$ and we obtain the desired result with $C=Le^{2D}$.
\end{proof}

\subsection{Sequences and quasi-geodesics with long-repetitions}
\label{subsec:quasi-geodesics-long-repetitions}

\subsubsection*{Sequences with long-repetitions.}

The notion of sequences with long-repetitions was introduced in \cite{Adamczewski-Bugeaud_dynamics-beta-shifts-diophantine-approximation_2007} and named as such in \cite[\S3]{Bilu_many-faces-Schmidt-subspace_2008}, which surveys how the former used it to prove transcendence results in combination with the subspace Theorem (and this continued in \cite{Bugeaud_Automatic-continued-fractions-transcendental-quadratic_2013}).

\begin{definition}[sequences with long-repetitions over $\Al$]
    \label{def:long-repetitions}
    Let $\Al$ be a non-empty set.
    Let $\varepsilon\in \R_{> 0}$.
    A sequence $X\in \Al^\N$ has \demph{$\varepsilon$-long-repetitions} when there is an increasing sequence of times $t_n\in \N$ 
    and words $U_n,V_n,W_n\in \Al^\star$ such that
    \begin{itemize}[noitemsep]
        \item $\len(U_n)>\varepsilon t_n$
        \item $X_0\dots X_{t_n-1}=W_nU_nV_nU_n$ 
    \end{itemize}
    A sequence has \emph{long-repetitions} when for some $\varepsilon\in \R_{>0}$ it has $\varepsilon$-long-repetitions.
\end{definition}

To a sequence $(\gamma_n)_n \in \Gamma^{\N}$ with $\gamma_0=id$, is associated its \demph{sequence of transitions} $X\in \Gamma^\N$ defined by 
\begin{equation*}
\forall n\in \N,  \quad X_{n}=\gamma_n^{-1}\gamma_{n+1}.
\end{equation*}
Conversely $\gamma$ is recovered as the sequence of prefixes $\gamma_0=id, \gamma_n=X_0\dots X_{n-1}$.

If $\gamma\in \Gamma^\N$ is a quasi-geodesic then its sequence of transitions $X\in \Gamma^\N$ is bounded so it belongs to a finite set, which we complete to a finite symmetric generating set $\Al$ of $\Gamma$, hence $X\in \Al^\N$.
(Beware however that the boundedness of $X$ does not ensure that $\gamma$ is quasigeodesic.)

From now on, we consider such a quasi-geodesic $\gamma\in \Gamma^\N$ whose sequence of transitions $X\in \Al^\N$ has long-repetitions. 
We will need to compare this sequence of transitions to other sequences obtained by cutting and pasting  well-chosen pieces: the following Lemma ensures that the new transition sequences yield quasi-geodesics.

\begin{lemma}[perturbations of quasi-geodesics]
\label{lem:sequences-to-An^pm.xi-are-quasigeodesic}
For $(K_1, K_0)\in \R_{\ge 1}\times \R_{\ge 0}$ there exist $(K_1',K_0')\in \R_{\ge 1}\times \R_{\ge 0}$ with the following property.
Let $(\gamma_n)_n \in \Gamma^\N$ be a $(K_1,K_0)$-quasi-geodesic with limit point $\xi\in \partial \Gamma$.
Assume that its sequence of transitions $X\in \Al^\N$ has long-repetitions: let $\varepsilon>0$ and $t_n\in \N$ and $W_n,U_n,V_n\in \Al^\star$ as in Definition \ref{def:long-repetitions}; and define the suffix-sequences $Z_n\in \Al^\N$ by $Z_n=X_{t_n}X_{t_{n+1}}\dots$ as well as the elements $A_n=W_nU_nV_nW_n^{-1} \in \Gamma$.

For $n\in \N$ large enough, the sequences 
$W_nU_nZ_n$ and $W_nU_nV_nU_nV_nU_nZ_n$
are $(K_1',K_0')$-quasi geodesics, whose limit points are respectively $A_n^{-1}\xi$ and $A_n\xi$.
\end{lemma}

To prove this lemma, we need another notion from the theory of Gromov hyperbolic spaces.
\begin{definition}[Local quasi-geodesic]
For constants $(K_1, K_0)\in \R_{\ge 1} \times \R_{\ge 0}$ and $L\in \R_{\ge 0}$, a function between two metric spaces $\phi \colon (S, d_S)\to (T, d_T)$ is an \demph{$L$-local $(K_1,K_0)$-quasi-isometry} when for every $s,s'\in S$ such that $d_S(s,s')\le L$ we have
\begin{equation*}
(1/K_1) \cdot d_S(s,s')-K_0 
\le 
d_T(\phi(s), \phi(s'))
\le
K_1 \cdot d_S(s,s')+K_0
\end{equation*}
When $(S,d_S)$ is a closed interval of $\Z$ or $\R$ (respectively of the form $[m,n]$, $[m,+\infty]$, $[-\infty,+\infty]$), we say that $\phi$ is a a $L$-local $(K_1, K_0)$-quasi-geodesic (segment, ray, geodesic) of $(T,d_T)$. 
\end{definition}

An important result is that in a Gromov $\delta$-hyperbolic spaces is the local to global property of quasi-geodesics see for example 
\cite[Théorème 5.21 and 5.22]{Ghys-Harpe_groupes-hyperboliques-gromov_1990}:
in a metric space $(T,d_T)$ that is $\delta$-hyperbolic, for all $(K_1, K_0)\in \R_{\ge 1} \times \R_{\ge 0}$ there exist $L\in \R_{\ge 0}$ and $(K_1', K_0')\in \R_{\ge 1} \times \R_{\ge 0}$ such that every $L$-local $(K_1, K_0)$-quasi-geodesic ray is a global $(K_1', K_0')$-quasi-geodesic.

\begin{proof}[Proof of Lemma \ref{lem:sequences-to-An^pm.xi-are-quasigeodesic}] 
Let $(T,d_T)=(\Gamma,d_\Al)$.
Assume $n$ is large enough so that $\len(U_n)>L$, where $L$ is the local parameter above. 
Notice that a subword of length $L$ appearing in one of the two sequences $W_nU_nZ_n$ or $W_nU_nV_nU_nV_nU_nZ_n$
must appear inside the sequence $W_nU_nV_nU_nZ_n$, so these sequences represent $L$-local $(K_1,K_0)$ quasi-geodesic rays, hence are $(K_1',K_0')$-quasi-geodesic rays. 
The computation of their limit points follows by applying the isometries $A_n^{\pm 1}$ to these sequences.
\end{proof}

\section{Cocompact arithmetic Fuchsian groups}

\label{sec:arithmetic-Fuchsian-groups}

\subsection{Definition as projective units of orders in quaternion algebras}

Cocompact arithmetic Fuchsian groups all arise (up to commensurability) as groups of units of quaternions algebras, through the following construction (see for example \cite[§6.2]{Morris_intro-arithmetic-groups_2015}).

Let $\K$ be a totally real number field with $\deg(\K/\Q)=d\in \N_{\ge 1}$ and ring of integers $\OO_\K$.
Denote its distinct embeddings $\sigma_1,\dots,\sigma_d\in \Hom(\K,\R)$ where $\sigma_1=\Id$ identifies $\K$ to a subfield of $\R$.
Each embedding $\sigma_j$ yields an archimedean absolute value on $\K$ by the formula $\xi \mapsto \lvert \sigma_j(\xi)\rvert$, for which the completion $\K_{\sigma_j}$ is $\R$ (this provide a complete set of representatives for its set of places at infinity).

Now choose  elements $(\alpha,\beta) \in \OO_\K^2$ with $\alpha,\beta>0$ such that:
\begin{itemize}[noitemsep, align=left]
  \item[If $d=1$] we require that there is no nontrivial rational solution $(x,y,z)\in \Q^3$ to the equation
  \begin{equation}\label{eq:isotropic}
         \alpha x^2+\beta y^2=z^2
     \end{equation}
  \item[If $d>1$] we require that for all $\sigma_j\ne \Id$, we have $\sigma_j(\alpha)<0, \sigma_j(\beta)<0$. This condition implies that in this case also, Equation \eqref{eq:isotropic} also has no nontrivial solutions in $\K^3$.
\end{itemize}
In this situation, we define the quaternion algebra $\QA=\left( \frac{\alpha,\beta}{\K}\right)$ as the $4$-dimensional $\K$-algebra with basis $(1,i,j,k)$ such that $i^2=\alpha,j^2=\beta$, $k=ij=-ji$.

The involution $\#\colon \QA \mapsto \QA$ is defined for $(t,x,y,z)\in \K$ by 
\begin{equation*}
    (t+xi+yj+zk)^\#=t-xi-yj-zk
\end{equation*}
This enables to define the linear trace form $\Tr \colon \QA\to \K$ and the quadratic norm form $\Nr \colon \QA\to \K$ for $q=t+xi+yj+zk \in \QA$ by:
\begin{equation*}
    \Tr(q)=q+q^\#=2t
    \qquad
    \Nr(q)=qq^\#=t^2-ax^2-by^2+abz^2
\end{equation*}
Define the linear function $\iota \colon \QA \to \Mat_2(\R)$ which sends $q=t+xi+yj+zk \in \QA$ to
\begin{equation*}
    \iota(q)=
    \begin{pmatrix}
     t+x\sqrt{\alpha} & \beta(y+z\sqrt{\alpha}) \\
     y-z\sqrt{\alpha} & t-x\sqrt{\alpha}
 \end{pmatrix}
\end{equation*}
which intertwines the quaternion involution, trace and norm with the matrix adjugate, trace and determinant.

The conditions on $\K$ and $\alpha,\beta$ ensure that the quadratic norm form has signature $(2,2)$ when we complete $\QA$ using the absolute value associated to $\sigma_1=\Id$ (we say that $\QA$ splits at $\sigma_1$), and signature $(4,0)$ in all other Archimedean completions $\QA_{\sigma_j}$ (we say that $\QA$ ramifies at $\sigma_j$).

The set $\OO_\QA=\{t+xi+yj+zk \colon (t,x,y,z) \in \OO_\K\}$ is an order of $\QA$, and its group of units of norm $1$
$$\OO_\QA^1=\{q\in \OO_\QA \colon \Nr(q)=1\}$$
yields a Fuchsian group $\iota(\OO_\QA^1)\subset \SL_2(\R)$.

\begin{definition}[cocompact arithmetic Fuchsian group] 
\label{def:arithmetic}
A cocompact Fuchsian group $\Gamma \subset \PSL_2(\R)$ is called \demph{arithmetic} when it is commensurable to a conjugate of some $\iota(\OO_\QA^1)$ as above.
\end{definition}

\begin{definition}[algebraic entries]
    A subgroup $\Gamma \subset \PSL_2(\R)$ is said to have \demph{algebraic entries} when for all $\gamma \in \Gamma$, all the coefficients of any lift to $\SL_2(\R)$ are algebraic numbers.
\end{definition}

\begin{remark}[algebraic conjugacy]
    Consider an arithmetic Fuchsian group commensurable with $g\iota(\OO_\QA^1)g^{-1}$ where $g\in \PSL_2(\R)$.
    It has algebraic entries if and only if the conjugating element $g$ has a lift in $\SL_2(\R)$ whose entries are algebraic numbers. To see the nontrivial implication, consider some $g \in \SL_2(\R)$ such that 
    for all $q$ in a finite index subgroup of $\OO_\QA^1$, $g\iota(q)g^{-1}$ has algebraic entries. Fix $q_1,..,q_4$ in this subgroup such that $\iota(q_i)$  are linearly independent over $\R$. Let $\Psi:M_2(\R)\to M_2(\R)^4$ given by
    $$\psi(h)=(h\iota(q_i)-(g\iota(q_i)g^{-1})h)_{1\leq i \leq 4}.$$
    This linear function is defined over $\bar{\Q}$ by assumption, and its kernel is the line $\R g$. Hence $g$ is proportional to a matrix with algebraic entries; dividing by the square root of its determinant, which is an algebraic number, we see that $g$ must have algebraic entries.
\end{remark}

\begin{remark}[no canonical embedding in $\PSL_2(\R)$] 
The akwardness in this definition arises from the fact that a cocompact arithmetic group does not in general have a preferred embedding in $\PSL_2(\R)$.
Indeed, one has leeway in the choices of $\alpha,\beta$ leading to the embedding $\iota$.
Thus, while it is always possible to choose a conjugate for which the entries lies in a quadratic extension of $\K$, there is in general no preferred choice there.
\end{remark}

\subsection{Heights and absolute values of unit quaternions}

On the quaternion algebra $\QA$ we have chosen a basis $(1,i,j,k)$, which leads to its identification with the free $\OO_\K$-module $\K^4$.
This enables to define the the \demph{naive height} of a quaternion $q=t+xi+yj+zk\in \OO_\QA$:
\begin{equation*}
H_\infty(t+xi+yj+zk)=
\prod_{\sigma \in \Hom(\K,\R)} 
\max\{ 
\lvert \sigma(t)\rvert, 
\lvert \sigma(x) \rvert,
\lvert \sigma(y) \rvert,
\lvert \sigma(z) \rvert
\}
\end{equation*}
Note that an integer quaternion $q\in \OO_\QA\setminus\{0\}$ has $H_\infty(q)\geq 1$.
It follows from the formulas for multiplication in the quaternion algebra that there exist $C>0$ (depending only on the choice of $\QA,\alpha,\beta$) such that for all $q,q'\in \QA$ we have
\begin{equation}
\label{eq:hauteur_et_multiplication}
     H_\infty(qq')\ll_C H_\infty(q)H_\infty(q')
 \end{equation}

Recall that we identified $\K$ as a subfield of $\R$ through $\sigma_1=\Id$.
We recall the following crucial property that on the group of unit integer quaternions, the height of is governed the quadratic absolute value.

\begin{lemma}[height and norm of unit quaternions]
\label{lem:distance_and_heights}
For a quaternion algebra $\QA$ with $\alpha,\beta$ as above, and a base point $o\in \Hyp^2$, there are constants $C,C'\in \R_{>0}$ such that on the group of unit integer quaternions $q \in \OO_\QA^1$, we have
\begin{equation*}
    H_\infty(q) \asymp_C  \|\iota(q)\|
    \quad \mathrm{and} \quad
    \lvert \dH(o,\iota(q)o)-2\log H_\infty(q) \rvert 
    \leq C'
\end{equation*}
\end{lemma}
\begin{proof}
For every embedding $\sigma\in \Hom(\K,\R)$ and a unit integer quaternion $q=t+xi+yj+zk\in \OO_\QA^1$ we have
\begin{equation*}
    \sigma(t)^2-\sigma(\alpha) \sigma(x)^2-\sigma(\beta)\sigma(y)^2+\sigma(\alpha\beta)\sigma(z)^2
    =\sigma(\Nr(q))=1
\end{equation*}
and if $\sigma\ne \Id$ then the choice of signs 
$\sigma(\alpha)<0$, $\sigma(\beta)<0$ 
ensures that the real quadratic form $T^2-\sigma(\alpha)X^2-\sigma(\beta)Y^2+\sigma(\alpha\beta)Z^2$ is positive definite, so its unit sphere is a non-degenerate ellipsoid. 
Hence for all $\sigma\ne \Id$ there exists $C_\sigma>0$ such that for all $q=t+xi+yj+zk\in \OO_\QA^1$ we have
\begin{equation}
\label{eq:majoration_aux_autres_places}
    C_\sigma^{-1} \leq 
    \max\{ 
    \lvert \sigma(t)\rvert, 
    \lvert \sigma(x) \rvert,
    \lvert \sigma(y) \rvert,
    \lvert \sigma(z) \rvert
    \} 
    \leq C_\sigma.
\end{equation}
and denoting $C=\prod_{\sigma \neq \Id} C_\sigma$ we have for all $q=t+xi+yj+zk\in \OO_\QA^1$ that
\begin{equation*}
    H_\infty(q)\asymp_{C} \max\{ 
    \lvert t\rvert, 
    \lvert x \rvert,
    \lvert y \rvert,
    \lvert z \rvert
    \}
\end{equation*}
Since the linear function $\iota \otimes \R \colon \QA\otimes \R \to \Mat_2(\R)$ is invertible, this $\max$-norm in the basis $(\Id,i,j,k)$ and the quadratic norm $q\mapsto \|\iota(q)\|$ are equivalent on the $\R$-vector space $\QA\otimes \R$, so after enlarging $C$ we obtain the first claim. 

By Equation \eqref{eq:norm_and_distance}, for all $\gamma \in \PSL_2(\R)$,
\begin{equation*}
     \lvert \dH(\ii,\gamma  \ii)-2\log \|\gamma\|  \rvert \leq \log 2
\end{equation*}
Using the first claim when $\gamma= \iota(q)$, we get the second one in the case $o=i$. By the triangular inequality, for every isometry $\gamma\PSL_2(\R)$ we have
$\lvert \dH(\ii,\gamma \ii)-\dH(o,\gamma o)\rvert \leq 2\dH(o,\ii)$
so we may change the base point and replace the constant $C'$ by $C'+2\dH(o,\ii)$.
 \end{proof}

\subsection{Heights is quasi-multiplicative along quasi-geodesics}

\begin{corollary}[height is quasi-multiplicative along quasi-geodesics]
    \label{cor:height-quasi-geodesic}
    Let $\Gamma = \iota(\OO^1_B)$ as above.
    For $(K_1, K_0)\in \R_{\ge 1}\times \R_{\ge 0}$ and $m\in \N_{\ge 2}$, there is $C(K_1,K_0,m) \in \R_{>0}$ with the following property.
    For every $N\in \N_{>0}$ and every $(K_1,K_0)$-quasi-geodesic segment $\gamma \colon [0,N] \to \Gamma$ with $\gamma_0=\Id$, and every non-decreasing sequence of $m+1$ integers $0=t_0\le \dots \le t_{m}=N$, if we choose for each $i\in \{1,\dots,m\}$ a quaternion $q_i \in \OO_\QA^1$ such that $\iota(q_i)=\gamma_{t_i}^{-1}\gamma_{t_{i+1}}$ then
    \begin{equation*}
        H_\infty(q_1\cdots q_m)\asymp_{C(K_1,K_0,m)} \prod_{i=1}^m H_\infty(q_i).
    \end{equation*}
\end{corollary}
\begin{proof}
We use again the fact (see \cite[Théorème 11]{Ghys-Harpe_groupes-hyperboliques-gromov_1990}) that there is $D>0$ such that every $(K_0,K_1)$-quasi-geodesic segment $\Hyp^2$ lies in the Hausdorff $D$-neighborhood of a genuine geodesic. 

Let us first prove the claim for $m=2$. We wish to show $H_\infty(q_1q_2)\asymp H_\infty(q_1)H_\infty(q_2)$.
Let $\bar{x} \colon [0, \dH(\ii,\gamma_N \ii)] \to \Hyp^2$ be the geodesic segment from $\ii$ to $\gamma_N \ii$. 
There exist a time $s_1\in [0, \dH(\ii,\gamma_N \ii)]$ such that $\dH(\bar{x}(s_1),\iota(q_1) \ii)\leq D$. In particular the triangular inequality gives $D_1,D_2\in [-D,D]$ such that $\dH(\ii, \iota(q_1) \ii) = \dH(\ii, \bar{x}(s_1))+D_1$ and $\dH(\ii, \iota(q_2) \ii)= D_2+\dH(\iota(q_1)^{-1}\bar{x}(s), \iota(q_2)$.
Since $\bar{x}$ is a genuine geodesic:
\begin{align*}
  \dH(\ii,\iota(q_1q_2) \ii) 
  & = \dH(\ii, \bar{x}(s_1))+\dH(\bar{x}(s_1), \iota(q_1q_2) \ii)\\
  & = \dH(\ii, \bar{x}(s_1))+\dH(\iota(q_1)^{-1}\bar{x}(s), \iota(q_2) \ii) \\
  & = \left(\dH(\ii, \iota(q_1) \ii)-D_1\right) + \left(\dH(\ii, \iota(q_2) \ii)-D_2 \right)
\end{align*}
hence
\begin{align*}
  \lvert \dH(\ii, \iota(q_1q_2) \ii)-\dH(\ii, \iota(q_1) \ii)-\dH(\ii, \iota(q_2) \ii) \rvert
  = \lvert D_1+D_2 \rvert \leq 2D
\end{align*}
By Lemma \ref{lem:distance_and_heights},
\begin{align*}
      & \lvert \dH(\ii, \iota(q_1) \ii) - 2\log H_\infty(q_1)\rvert \leq C' \\
      & \lvert \dH(\ii, \iota(q_2) \ii) - 2\log H_\infty(q_2)\rvert\leq C' \\
      & \lvert \dH(\ii, \iota(q_1q_2) \ii) - 2\log H_\infty(q_1q_2) \rvert \leq C'
\end{align*}
Therefore, using the triangular inequality, we get
\begin{equation*}
  2\left|\log \tfrac{H_\infty(q_1q_2)}{H_\infty(q_1)H_\infty(q_2)}\right| 
  \leq 3C'+\lvert
  \dH(\ii, \iota(q_1q_2) \ii)-\dH(\ii, \iota(q_1) \ii)-\dH(\ii, \iota(q_2) \ii)\rvert
  \leq 3C'+2D
\end{equation*}
which completes the case $m=2$ with $C(K_1,K_0,2)= \exp(\tfrac{1}{2}\left(3C'+2D\right))$.

Now that we have the statement for $m=2$, an easy induction shows that it holds for all $m\in \N_{\ge 2}$ with $C(K_1,K_0, m+1)=C(K_1,K_0,2)^{m}$.
\end{proof}

\section{Transcendence of endpoints of quasi-geodesics}
\label{sec:stammering-quasi-geodesic-transcend}

The goal of this subsection is to prove our main result.

\begin{theorem}[quasi-geodesics with long-repetitions have transcendent ends]
    \label{thm:transcendence-quasi-geodesics-long-repetitions-arithmetic-cocompact-Fuschsian}
    Let $\Gamma\subset \PSL_2(\R)$ be a cocompact arithmetic group with algebraic entries, conjugate to a subgroup of some $\iota(\OO_B^1)$.
    Consider a quasi-geodesic ray $\gamma \in \Gamma^\N$ with limit $\xi\in \partial \Gamma \subset \R \sqcup \{\infty\}$.
    If its transition sequence has long-repetitions, then we have the dichotomy:
    \begin{itemize}[noitemsep]
        \item Either $\xi$ is a fixed point of a hyperbolic matrix $\gamma \in \Gamma$
        \item Or $\xi$ is transcendental (and $\xi \neq \infty$).
    \end{itemize}

\end{theorem}

Our proof is guided by that of \cite[Theorem 1]{Bugeaud_Automatic-continued-fractions-transcendental-quadratic_2013}, except that we work over a number field $\K$ instead of $\Q$.
Let us recall here the simplest formulation of the Schmidt subspace Theorem tailored to our needs.
See \cite{Schmidt_Diophantine-approximation_1980} for the original theorem and \cite{Bilu_many-faces-Schmidt-subspace_2008} for a survey of its generalizations and applications in diophantine approximation.

\begin{theorem}[Schmidt subspace Theorem]
\label{thm:Schmidt-subspace-naive}
Let $\K$ be a totally real number field with embeddings $\sigma_j \in \Hom(\K,\R)$ as above. 
For each embedding $\sigma_j \in \Hom(\K,\R)$, choose $r$ linear forms in $r$ variables $(\ell_{1}^{j},\dots, \ell_{r}^{j})\in \Hom_{\R}(\R^r, \R)^r$ with algebraic coefficients that are linearly independent.
Then for every $\varepsilon\in \R_{>0}$, the integral solutions $q\in \OO_{\K}^{r}$ of the inequality
\begin{equation*}
\prod_{\sigma_j \in \Hom(\K,\R)}
\prod_{j=1}^{r}
\left| \ell_{i}^j(\sigma_j(q)) \right|
\le
H_{\infty}(q)^{-\varepsilon}
\end{equation*}
are contained in finitely many proper linear subspaces of $\K^{r}$.
\end{theorem}

It turns out that our Fuchsian group theoretic perspective leads to a conceptual understanding 
of the (sometimes miraculous and convoluted) computations in the \cite[proof of Theorem 1]{Bugeaud_Automatic-continued-fractions-transcendental-quadratic_2013}.

\subsection{Main actors in the proof of Theorem \ref{thm:transcendence-quasi-geodesics-long-repetitions-arithmetic-cocompact-Fuschsian}}

Let $\Gamma$ be a subgroup of $\PSL_2(\R)$ for which there exists $g\in \PSL_2(\overline{\Q})$ such that $g\Gamma g^{-1} \subset \iota(\OO^1_\QA)$. 
Here we begin the proof of Theorem \ref{thm:transcendence-quasi-geodesics-long-repetitions-arithmetic-cocompact-Fuschsian} and introduce the main actors of the play which are four linear forms $L_i\in \Hom_\K(\QA, \R)$ on the quaternion algebra and a sequence of unit quaternions $q_n\in \OO_\QA^1$.
 
We have a $(K_1,K_0)$-quasi-geodesic ray $\gamma \in \Gamma^\N$ with limit point $\xi \in \partial \Gamma$. 
Fix a finite symmetric generating set $\Al\subset \Gamma$ for which its transition sequence satisfies $X\in \Al^\N$.
By assumption $X$ has long-repetitions.

The proof is by contradiction: we assume the point $\xi$ is algebraic (or $\infty$), but not a fixed point of a nontrivial hyperbolic element of $\Gamma$.
  
By conjugating $\Gamma$ in $\PSL_2(\R)$ by either one or the other (according to whether $\xi\ne \infty$ or $\xi=\infty$) of the following matrices with algebraic entries 
\begin{equation*}
    \begin{pmatrix}
     1 & \xi \\
     0 & 1
 \end{pmatrix}
 \quad \mathrm{or} \quad
 \begin{pmatrix}
     0 & -1 \\
     1 & 0
 \end{pmatrix}
\end{equation*}
we may and will assume that $\xi=0 \in \R\sqcup \{\infty\}=\partial \Hyp^2$. 
This changes the conjugating matrix $g$, but it is still with algebraic coefficients.

\subsubsection*{The forms $L_i$.}
On the quaternion algebra $\QA \simeq \K^4$, we define the four linear forms $L_{1},L_{2},L_{3}, L_{4}\in \Hom_\K(\QA, \R)$ from the entries of $g^{-1}\iota(\cdot)g$, so that for any $q\in \QA$:
\begin{equation*}
\begin{pmatrix}
     L_{2}(q) & L_{1}(q) \\
     L_{4}(q) & L_{3}(q)
 \end{pmatrix}=g\iota(q)g^{-1}.
\end{equation*}
The peculiar numbering of these forms is to have them match the forms $L_1,L_2,L_3,L_4$ considered in \cite[Theorem 1]{Bugeaud_Automatic-continued-fractions-transcendental-quadratic_2013}, up to some sign change. These forms have algebraic coefficients with respect to the basis $(1,i,j,k)$, because our conjugating element $g$ has algebraic entries, and $\iota$ involves only the algebraic numbers $\sqrt{\alpha}$ and $\beta$. Moreover, they are linearly independent.

\subsubsection*{The sequence $q_n\in \OO_\QA^1$.}
Now recall that the transition sequence $X\in \Al^\star$ has long-repetitions:
fix $\varepsilon>0$, an increasing sequence of times $t_n\in \N$ and sequences of words $W_n,U_n,V_n\in \Al^\star$ such that $\len(U_n)>\varepsilon \len(W_nU_nV_nU_n)$
and $X_0\dots X_{t_n-1}=W_nU_nV_nU_nU_n$.
We also denote the suffix-sequences $Z_n\in \Al^\N$ by $Z_n=X_{t_n}X_{t_{n+1}}\dots$ so that $X=W_nU_nV_nU_nZ_n$.

Finally define the hyperbolic matrices $A_n\in \Gamma$ and the quaternions $q_n \in \OO_\QA^1$ by
\begin{equation*}
    A_n = W_n U_nV_nW_n^{-1}\in \Gamma
    \qquad
    A_n=g^{-1}\iota(q_n)g.
\end{equation*}
We also let $u_n,v_n,w_n \in \OO_\QA^1$ be the quaternions such that $g^{-1}\iota(u_n, v_n, w_n)g = (U_n, V_n, W_n)$. 

Let us conclude this preparatory subsection with the following observation.

\begin{lemma}[$L_1(q_n)\neq 0$]
\label{lem:L1_qn_non-0}
For $n\in \N$ large enough $\iota(q_n)\in \PSL_2(\R)$ is hyperbolic and $L_1(q_n)\neq 0$.
Thus we may will assume (up to extraction) that for all $n\in \N$ we have 
$L_1(q_n)\ne 0$.
\end{lemma}
\begin{proof} 
Since the group $\Gamma$ is cocompact and torsion-free, every non-trivial element is hyperbolic. 
Since $\iota(q_n)$ is conjugate to $\iota(u_n v_n)$, our first task is to show that $\iota(u_nv_n)\ne \Id$.
Since $U_nV_n$ yields a $(K_1,K_0)$-quasi-geodesic segment, we have
\begin{equation*}
    \dH(\ii, \iota(u_nv_n)\ii)\geq \tfrac{1}{K_1}\len(U_nV_n)-K_0
\end{equation*}
but $\len(U_n)\to \infty$ so for $n$ large enough we have $\len(U_n)>K_0/K_1$ ensuring that $\iota(u_nv_n)$ acts non-trivially on the hyperbolic plane.

Let $n$ be large enough so that $g^{-1}\iota(q_n)g$ is hyperbolic.
If $L_1(q_n)=0$ then it sends $\xi=0$ to
\begin{equation*}
    g^{-1}\iota(q_n)g(\xi)=
    \frac{L_2(q_n)\xi+L_1(q_n)}{L_4(q_n)\xi+L_3(q_n)}=0
\end{equation*}
namely $\xi=0$ is a fixed point of a hyperbolic element of $\Gamma$, which contradicts our assumption.
\end{proof}

\subsection{Bounding heights and the linear forms \texorpdfstring{$L_i$}{Li}}

In this subsection, we estimate the size of each form $L_i$ on the sequence of integer points $q_n \in \OO_\QA$, and compare them to the heights $H_\infty(q_n)$ and $H_\infty(u_n)$. 

We will make extensive use of the symbols $\ll$ and $\asymp$ without reference to the implied constants: these positive reals depend only on the data of the problem and setup, the quaternion algebra $\QA$ and the embedding $\iota$, the quasi-isometry constants $(K_1,K_0)$ and the conjugating element $g$, to mention a few. 
The important point to check at each step of the proof is that they do not depend on $n$, the index of the sequences $W_n,U_n,V_n,q_n$. 

Since our goal is to apply the Subspace Theorem to the sequence of integer points $q_n$, we must control their heights, and compare it with the height of $u_n$.

\begin{lemma}[controlling height of $q_n$ by height of $u_n$] 
There exist $\theta\in \R_{>1}$ such that
\begin{equation}\label{eq:majorationHq}
  H_\infty(q_n)\ll H_\infty(w_n)^2 H_\infty(u_n)H_\infty(v_n) \ll H_\infty(u_n)^\theta
\end{equation}
Moreover $\lim_{n\to \infty} H_\infty(u_n)=+\infty$.
\end{lemma}
\begin{proof}
Since $q_n=w_n u_n v_n w_n^{-1}$, 
three successive applications of the inequality \eqref{eq:hauteur_et_multiplication} gives
\begin{equation*}
    H_\infty(q_n)\ll H_\infty(w_n)^2 H_\infty(u_n)H_\infty(v_n).
\end{equation*}
Since the word $W_nU_nV_n$ yields a $(K_1,K_0)$-quasi-geodesic in $g\iota(\OO_\QA^1)g^{-1}$ we have
\begin{equation*}
\dH(\ii, \iota(w_n) \ii)
\leq K_1\len(W_n)+K_0 
\qquad
\dH(\ii, \iota(v_n) \cdot \ii)
\leq K_1\len(V_n)+K_0 
\end{equation*}
On the other hand,
\begin{equation*}
    \dH(\ii, \iota(u_n) \cdot \ii)\geq \tfrac{1}{K_1}\len(U_n)-K_0
\end{equation*}
Since $\len(U_n)\to +\infty$, this implies that $H_\infty(u_n)\to +\infty$. The condition $\varepsilon$-long repetition implies $\len(U_n)\geq \varepsilon \len(W_nU_nV_n)$ so combining these inequalities, we obtain with denoting $\kappa_1=\frac{\varepsilon}{K_1^2}$ and $\kappa_0 = K_0(1+\kappa_1)$ that 
\begin{equation*}
    \dH(\ii, \iota(u_n)\cdot \ii) \geq \kappa_1 \dH(\ii, \iota(w_n)\ii)-\kappa_0
    \qquad
    \dH(\ii, \iota(u_n)\cdot \ii) \geq \kappa_1 \dH(\ii, \iota(v_n)\ii)-\kappa_0
\end{equation*}
By Lemma \ref{lem:distance_and_heights}, this can be rewritten in terms of heights
\begin{equation*}
    \log H_\infty(u_n) \geq \kappa_1 \log H_\infty(w_n) -C'-\tfrac{1}{2} \kappa_0
    \qquad
    \log H_\infty(u_n) \geq \kappa_1 \log H_\infty(v_n) -C'-\tfrac{1}{2} \kappa_0
\end{equation*}
hence
\begin{equation*}
    H_\infty(u_n) \gg H_\infty(w_n)^{\kappa_1}
    \qquad 
    H_\infty(u_n) \gg H_\infty(v_n)^{\kappa_1}
\end{equation*}
and with $\theta=3/\kappa_1+1$ we have 
$H_\infty(w_n)^2 H_\infty(u_n)H_\infty(v_n) \ll H_\infty(u_n)^\theta$ as desired.
\end{proof}

Our next task is to get information on the size of the linear forms $L_i$.

\begin{lemma}[Estimates on $L_i(q_n)$] 
\label{lem:estimates_Li_qn}
We have for all 
\begin{equation}
\label{eq:majorationL4}
\lvert L_4(q_n) \rvert 
\ll H_\infty(w_n)^2 H_\infty(u_n)H_\infty(v_n)    
\end{equation}
\begin{equation} 
\label{eq:produitL2L3}
 \lim_{n\to \infty} L_2(q_n)L_3(q_n)=1
\end{equation}
\begin{equation} 
\label{eq:majorationL1L4}
    \lvert L_1(q_n)L_4(q_n)\rvert
    \ll H_\infty(u_n)^{-2} \ll H_\infty(q_n)^{-2/\theta}
\end{equation}
\begin{equation} 
\label{eq:asympL1}
  \lvert L_1(q_n)\rvert 
  \ll H_\infty(u_n)^{-3} \ll H_\infty(q_n)^{-3/\theta}.
\end{equation}
\end{lemma}
\begin{proof}
Equation \eqref{eq:majorationL4} follows from \eqref{eq:majorationHq} by continuity of the linear form $L_4$.

By Lemma \ref{lem:sequences-to-An^pm.xi-are-quasigeodesic}, there exist $(K_1', K_0')\in \R_{\ge 1}\times \R_{\ge 0}$ such that for all $n\in \N$, the three sequences
\begin{equation*}
    W_nU_nV_nU_nZ_n, 
    \qquad 
    W_nU_nZ_n, 
    \qquad 
    W_nU_nV_nU_nV_nU_nZ_n
\end{equation*}
yield (prefix sequences that are) $(K_1',K_0')$-quasi-geodesic rays in $\Gamma$, with respective endpoints 
 \begin{equation*}
    \xi=0,
    \qquad 
    A_n^{-1}\cdot \xi=
    -\frac{L_1(q_n)}{L_2(q_n)}, 
    \quad
    A_n\cdot \xi=
    \frac{L_1(q_n)}{L_3(q_n)}.
\end{equation*}

Apply Lemma \ref{lem:close-quasi-geodesic-endpoints} to the two quasi-geodesic rays $W_nU_nV_nU_nZ_n$ and $W_nU_nZ_n$ with respective endpoints $\xi$ and $A_n^{-1}\xi$, whose beginning coincide with $W_nU_n$, we get
\begin{equation*}
    \lvert \xi-A_n^{-1}\xi \rvert 
    \ll \exp(-\dH(\ii, g^{-1}\iota(w_n u_n)g \ii))
    =\exp(-\dH(g \cdot \ii, \iota(w_n u_n ) g\cdot \ii))
\end{equation*}
where the implied constant does not depend on $n$.
Applying Lemma \ref{lem:distance_and_heights} with the base point $o=g \cdot \ii$, we may rewrite this inequality (after increasing the implied constant) as
\begin{equation*}
    \left|\frac{L_1(q_n)}{L_2(q_n)}\right| 
    \ll H_\infty(w_n u_n)^{-2}
\end{equation*} 
By Corollary \ref{cor:height-quasi-geodesic}, which applies since $W_nU_n$ represents a $(K_1,K_0)$-quasi-geodesic segment, we get
\begin{equation}
\label{eq:majorationL1surL2}
\left|\frac{L_1(q_n)}{L_2(q_n)}\right|
\ll H_\infty(w_n)^{-2} H_\infty(u_n)^{-2}.    
\end{equation}
We may repeat the same reasoning to the quasi-geodesics $W_nU_nV_nU_nZ_n$ and $W_nU_nV_nU_nV_nU_nZ_n$ with endpoints $\xi$ and $A_n\xi$, whose beginning coincides with $W_nU_nV_nU_n$, to obtain
\begin{equation}
\label{eq:majorationL1surL3}
\left|\frac{L_1(q_n)}{L_3(q_n)}\right|\ll H_\infty(w_n)^{-2} H_\infty(u_n)^{-4} H_\infty(v_n)^{-2}.
\end{equation}
Multiply Equations \eqref{eq:majorationL1surL2} and \eqref{eq:majorationL1surL3} then take the square root to get 
\begin{equation}
    \label{eq:majorationL1L1parL2L3}
    \lvert L_1(q)\rvert \ll 
    \sqrt{\lvert L_2(q_n)L_3(q_n)\rvert} 
    \cdot H_\infty(w_n)^{-2}H_\infty(v_n)^{-1}H_\infty(u_n)^{-3}
\end{equation}
then multiply by Inequality \eqref{eq:majorationL4}, to get that for some $C>0$:
\begin{equation*}
    \lvert L_1(q_n)L_4(q_n)\rvert 
    \ll_C \sqrt{\lvert L_2(q_n)L_3(q_n)\rvert} H_\infty(u_n)^{-2}.
\end{equation*}
Recall that the matrix $A_n$ has determinant one, so $L_2(q_n)L_3(q_n)=1+L_1(q_n)L_4(q_n)$.
For all real $t\in \R$ we have $\sqrt{\lvert 1+t\rvert}\leq 1+\lvert t\rvert$. 
Applied to $t=L_1(q_n)L_4(q_n)$, we get
\begin{equation*}
    \lvert L_1(q_n)L_4(q_n) \rvert \leq 
    C (1+\lvert L_1(q_n)L_4(q_n)\rvert ) H_\infty(u_n)^{-2}
\end{equation*}
Since $\lim_n H_\infty(u_n)^{-2} = 0$ and $t \in [0,+\infty) \mapsto t/(1+t) \in [0, 1)$ increases from $0$ to $1$, we deduce that $\lim_n \lvert L_1(q_n)L_4(q_n)\rvert=0$ hence
$L_2(q_n)L_3(q_n)=1+L_1(q_n)L_4(q_n)$ yields \eqref{eq:produitL2L3}; and moreover the previous asymptotic inequality simplifies to 
\begin{equation*}
    \lvert L_1(q_n)L_4(q_n) \rvert \ll H_\infty(u_n)^{-2}
\end{equation*}
which proves the first part of \eqref{eq:majorationL1L4} and the second is deduced from \eqref{eq:majorationHq}.

Finally since $\lim_n L_2(q_n)L_3(q_n) = 1$ the \eqref{eq:majorationL1L1parL2L3} simplifies and implies \eqref{eq:asympL1}.
\end{proof}

\begin{lemma}[no constant subsequences]
\label{lem:qn_notconstant}
    The sequence $q_n$ does not have constant subsequences.
\end{lemma}
\begin{proof}
    A constant subsequence would have $L_1(q_n)=\lim_n L_1(q_n)=0$ contradicting Lemma \ref{lem:L1_qn_non-0}.
\end{proof}

 From this, we deduce that at least one of the forms $L_2,L_3,L_4$ must be large:
\begin{lemma}[max-coefficient diverges] \label{lem:L234unbounded}
We have
$\lim_{n\to \infty} 
\max\{
\lvert L_2(q_n)\rvert ,
\lvert L_3(q_n)\rvert,
\lvert L_4(q_n)\rvert\}
=+\infty$.
\end{lemma}
\begin{proof}
    Recall that $\lim_n L_1(q_n)=0$.
    If  along a subsequence all $\lvert L_2(q_n)\rvert , \lvert L_3(q_n)\rvert, \lvert L_4(q_n)\rvert$ are bounded then $g\iota(q_n)g^{-1}$ stays in a compact subset of $\PSL_2(\R)$, but as $\Gamma$ is discrete $g\iota(q_n)g^{-1}$ takes only finitely many values, contradicting Lemma \ref{lem:qn_notconstant}.
\end{proof}

We will repeatedly  use the following linear independence result.
\begin{lemma}[$L_1$ is linearly independent with $L_2, L_3$]
\label{lem:L1_lindep_L2-L3}
Let $k\in\{2,3\}$ and $\lambda_1,\lambda_k\in \R$.
If for infinitely many $n$ we have 
$\lambda_1 L_1(q_n) + \lambda_j L_k(q_n)=0$ 
then $\lambda_1=\lambda_k=0$.
\end{lemma}
\begin{proof}
Since $\lim_n L_2(q_n)L_3(q_n) = 1$, we may assume $n$ large enough so that $L_k(q_n)\ne 0$.
Hence by assumption,
$\lambda_1 L_1(q_n)/L_k(q_n) +\lambda_k  = 0$.
By \eqref{eq:majorationL1surL2} and \eqref{eq:majorationL1surL3}, the ratio $L_1/L_k$ goes to zero so $\lambda_k=0$, thus $\lambda_1 L_1(q_n)=0$, and as $L_1(q_n)\neq 0$ we deduce $\lambda_1=0$.
\end{proof}

\subsection{Application of the subspace Theorem}

We conclude the proof with a case analysis using the subspace Theorem \ref{thm:Schmidt-subspace-naive} except in trivial cases.

Let $r\in \{0,1,2,3,4\}$ be the smallest possible dimension of a $\K$-vector subspace of $\QA$ containing infinitely many elements of the sequence $q_n$, and let $E$ be such a subspace of dimension $r$. The space $E$ inherits the integral structure of $\QA$, so we will identify it with $\K^r$ so that $\OO_\QA \cap E$ is identified with $\OO_\K^r$.
After extraction of a subsequence we may now assume that for all $n\in \N$ we have $q_n \in E$.
We distinguish cases according to the dimension $r$ of $E$, to obtain a contradiction.

In the cases $r=2,3,4$, this contradiction will be a consequence of the subspace Theorem. 
For this, we will choose carefully linearly independent forms $(\ell_{i}^{j})_{1\leq i \leq r}$ corresponding to the trivial embedding $\QA \to \R^4$, and for the each other embedding $\sigma_j \ne \Id$, we will choose for the $(\ell_{i}^{j})_{1\leq i \leq r}$ any basis of the dual of $E$: these choices are irrelevant since by \eqref{eq:majoration_aux_autres_places} for $\sigma_j \neq \Id$ we have 
$\lvert \ell_{i}^j(\sigma_j(q_n))\rvert \ll 1$ 
where the implied constant depends on the choice of the linear forms $\ell_{i}^j$ but not on $n$.

\subsubsection*{The case $r=0$}

Since $q_n\in \OO_\QA^1$ is a unit, $q_n\neq 0$ so $d=0$ is impossible.

\subsubsection*{The case $r=1$}

For any integers $n>0$, the elements $q_n$ and $q_0$ must be collinear: there exists $\lambda_n \in \K$ such that $q_n=\lambda_n q_0$, but since both are norm $1$ units, $\lambda_n=\pm 1$, so the sequence $(q_n)_n$ takes at most two values contradicting Lemma \ref{lem:qn_notconstant}.

\subsubsection*{The case $r=2$}

By \eqref{eq:produitL2L3} we have $\lim_n L_2(q_n)L_3(q_n)=1$ so there is an index $k\in \{2,3\}$ such that for infinitely many $n$ we have 
$\lvert L_k(q_n) \rvert \leq 2$.
By Lemma \ref{lem:L1_lindep_L2-L3}, the two linear forms $\ell_1^1=L_1, \ell_2^1=L_k$ restricted to $E$, are linearly independent.
As mentioned before, for each $j\neq 1$, we choose two $\K$-linear forms $(\ell_i^j)_{1\leq i \leq 2}$ so that they form a basis of the dual space $\Hom_\K(E, \K)$ and those satisfy $\lvert \ell_{i}^j(q_n)\rvert_j\ll 1$.

We have the chain of upper bounds, the last following from equation \eqref{eq:asympL1}:
\begin{equation*}
    \prod_{j=1}^d \prod_{i=1}^2 \lvert \ell_i^j(\sigma_j(q_n))\rvert 
    \ll \lvert L_1(q_n)L_k(q_n)\rvert 
    \leq 2\lvert L_1(q_n)\rvert
    \ll H_\infty(q_n)^{-2/\theta}
\end{equation*}
We may now apply the Subspace Theorem \ref{thm:Schmidt-subspace-naive}: the sequence $(q_n)_n$ lies in finitely many proper $\K$-subspaces of $E$, hence there exists a proper subspace which contains infinitely many of them, contradicting the minimality of the dimension $r$.

\subsubsection*{The case $r=3$}

Here we will distinguish two subcases, according to whether the trace of $q_n$ is bounded or not.
We refer to the cautionary examples \ref{eg:paper-folding_F2} and \ref{eg:paper-folding_pi_1_Sigma} showing (constructively) that in any lattice $\Gamma\subset \PSL_2(\R)$ there are many quasi-geodesics with long-repetitions for which the sequence $\Tr(q_n)$ has infinitely many bounded terms.

\subsubsection*{Subcase: $\lvert \Tr(q_n)\rvert $ is bounded.}

Note by definition of $L_2, L_3$, the properties of $\iota$ and conjugacy by $g$ we have: 
$\lvert L_2(q_n)+L_3(q_n)\rvert =
\lvert \Tr(g^{-1} \iota(q_n) g) \rvert = \lvert \Tr(\iota(q_n)) \rvert = \lvert \Tr(q_n)\rvert$ is bounded. 
By \eqref{eq:produitL2L3}, the product $\lvert L_2(q_n)L_3(q_n)\rvert$ is bounded, so both $\lvert L_2(q_n)\rvert $ and $\lvert L_3(q_n)\rvert$ are bounded. 
With Lemma \ref{lem:L234unbounded}, this implies that $\lvert L_4(q_n)\rvert$ must tend to infinity.
We deduce that the three forms $L_1,L_2,L_4$, restricted to $E$, are linearly independent; for if $\lambda_1,\lambda_2,\lambda_4\in \R$ satisfy
$$\lambda_1 L_1(q_n) +\lambda_2 L_2(q_n) + \lambda_4 L_4(q_n)=0$$
then since $L_1(q_n)$ and $L_2(q_n)$ are bounded and $L_4(q_n)$ is not, we must have $\lambda_4=0$, and Lemma \ref{lem:L1_lindep_L2-L3} implies $\lambda_1=\lambda_2=0$.

For the embedding $\sigma_1$ we choose $\ell_{1}^{1}=L_1, \ell_{2}^{1}=L_2, \ell_{3}^{1}=L_4$, and as mentioned before for each $j\neq 1$ we choose three $\K$-linear forms $(\ell_i^j)_{1\leq i \leq 3}$ so that they form a basis of the dual space $\Hom_\K(E, \K)$ and those satisfy $\lvert \ell_{i}^j(q_n)\rvert_j\ll 1$.
We have
$$\prod_{v\in S_\infty} \prod_{i=1}^3 \left|\ell_{i}^j(\sigma_j(q_n))\right|
\ll \lvert L_1(q_n)L_2(q_n)L_4(q_n)\rvert$$
and since $L_2(q_n)$ is bounded, using \eqref{eq:majorationL1L4}, we get
$$\prod_{v\in S_\infty} \prod_{i=1}^3 \left|\ell_{i}^j(\sigma_j(q_n))\right|
\ll H_\infty(q_n)^{-2/\theta}.$$
Thus we can apply the Subspace Theorem \ref{thm:Schmidt-subspace-naive} to obtain as before a contradiction on the minimality of the dimension $r$.

\subsubsection*{Subcase: $\lvert \Tr(q_n)\rvert$ is unbounded.}

Up to extracting a subsequence, assume that $\lvert \Tr(q_n)\rvert \to +\infty$.
As the product $L_2(q_n)L_3(q_n)$ approaches $1$, the sum $\lvert L_2(q_n)+L_3(q_n)\rvert =\lvert \Tr(q_n)\rvert$ approaches $\infty$, so up to extraction one of $L_2,L_3$ tends to zero and the other to infinity, say $L_{k_0}, L_{k_\infty}$ respectively.

Let's show that the three linear forms $L_1,L_2,L_3$ are linearly independent over $E$; for if $\lambda_1,\lambda_2,\lambda_3\in \R$ are such that for all $n$
\begin{equation*}
    \lambda_1 L_1(q_n) +\lambda_{k_0} L_{k_0}(q_n)+\lambda_{k_\infty} L_{k_\infty}(q_n) =0
\end{equation*}
but as $L_1(q_n)$ and $L_{k_0}(q_n)$ both tend to zero, we must have $\lambda_{k_\infty}=0$, hence by Lemma \ref{lem:L1_lindep_L2-L3} we also have $\lambda_{k_0}=0$. 

We thus choose $\ell_{1}^1=L_1$ and $\ell_{2}^1=L_2$, $\ell_{3}^1=L_3$ and the other $\ell_j^i$ for $j>1$ restricting to a basis of $\Hom(E,\K)$ as before.
With equations \eqref{eq:produitL2L3} and \eqref{eq:asympL1} we find:
\begin{equation*}
    \prod_{j=1}^d 
    \prod_{i=1}^3 
    \lvert\ell_{i}^j(\sigma_j(q_n))\rvert
    \ll \lvert L_1(q_n)L_2(q_n)L_3(q_n)\rvert
    \ll  H_\infty(q_n)^{-3/\theta}
\end{equation*}
so the Subspace Theorem \ref{thm:Schmidt-subspace-naive} applies and yields a contradiction on the minimality of $r$.

\subsubsection*{The case $r=4$}

In this case, we set for $j=1$ and $i\in \{1,2,3,4\}$ the forms $\ell_{i}^1=L_i$ which are clearly linearly independent over $E=\QA$, and for $j>1$ we choose the coordinates forms $\ell_{i}^j$.

Again, by  \eqref{eq:majoration_aux_autres_places} we have $\prod_{j>1} \lvert \ell_i^j(q_n)\rvert \ll 1$. By \eqref{eq:majorationL1L4} and  \eqref{eq:produitL2L3}, we deduce that if $n$ is large enough
\begin{equation*}
\prod_{j=1}^d \prod_{i=1}^4 \left|\ell_{i}^j(\sigma_j(q_n))\right|
\ll \lvert L_1(q_n)L_2(q_n)L_3(q_n)L_4(q_n)\rvert
\ll H_\infty(q_n)^{-2/\theta}
\end{equation*}
so the Subspace Theorem \ref{thm:Schmidt-subspace-naive} applies and yields again a contradiction on the minimality of $r$.

\subsection*{Conclusion}
In all case we get a contradiction:
this means that under the assumption that $\xi$ is algebraic, it must be fixed by an element in $\Gamma$ as desired.

\section{Simple geodesics have long-repetitions}
\label{sec:simple-subaffine-complexity}

In this subsection, we consider a cocompact lattice $\Gamma\subset \PSL_2(\R)$, so that $\Sigma=\Gamma\backslash \Hyp^2$ is a closed hyperbolic surface. Fix a simple geodesic ray $x\colon [0,+\infty) \hookrightarrow \Sigma$: the goal is to describe an associated quasi-geodesic sequence in $\Gamma$ and show that its transition sequence $X$ has long-repetitions.
%
%

\subsection{Dirichlet domains and cutting sequences of geodesic rays}
\label{subsec:Dirichlet-domains}

\subsubsection{Dirichlet domains (whose vertices avoid the orbit of a geodesic)}

Let us recall (from \cite[Théorème VI.1.2, Proposition VI.1.3]{HPS_uniformisation_2010}) the notion and properties of Dirichlet fundamental domains for the action of $\Gamma$ on $\Hyp^2$. 
%
For $p_o\in \Hyp^2$, its \demph{Dirichlet domain} is defined as the subset $D(p_o)=\{p\in \Hyp^2 \colon d(p, p_o) = d(p, \Gamma\cdot p_o)\}$ of points in $\Hyp^2$ that are closer to $p_o$ than any other point in its $\Gamma$-orbit.
This is a fundamental domain for the action of $\Gamma$ on $\Hyp^2$, and it is the convex hull of a polygon $\partial D(p_o)$ with $4g$ vertices $P_0, P_1,\dots, P_{4g}=P_0$ and edges $Q_1,\dots, Q_{4g}$ that we enumerate in clockwise cyclic order, such that $\partial Q_i = (P_{i-1}, P_{i})$.

The function sending $p_o$ to the tuple of points $(P_1,\dots, P_{4g})$ is locally bilipschitz on its image so we may choose such a Dirichlet domain $D(p_o)$ whose vertices $P_i$ avoid any subset of $\Hyp$ of Hausdorff dimension $<2$, such as the set of all lifts or our geodesic ray $x$, which is $\Gamma$-invariant.
From now on, we fix such a Dirichlet domain $D$ and forget the point $p_o$ from the notation.

For each edge $Q_i$ there is a unique $\alpha_i \in \Gamma$ such that $D \cap \alpha_i(D) = Q_i$, and the set $\Al=\{\alpha_1,\dots,\alpha_{4g}\}$ is a symmetric generating set for $\Gamma$. 
Denote by $\sigma$ the involution of $\{1,\dots,4g\}$ such that $\alpha_i^{-1}(Q_i)=Q_{\sigma(i)}$.
Endow the Cayley graph $Cay(\Gamma,\Al)$ with the word metric with respect to $\Al$: it admits a geometric realisation as a dual graph to the tessellation $\Gamma\cdot \partial D$, by fixing its vertices to be the $\Gamma$-orbit of a base point $o\in \mathring{D}$, and connecting for every $(\gamma,\alpha_i)\in \Gamma\times \Al$ the vertices $\gamma o \in \gamma D$ to $\gamma \alpha_i \cdot o \in \gamma \alpha_i \cdot D$ by an edge labelled $\alpha_i$.
This geometric realisation yields a quasi-isometric embedding $\rho_o\colon (\Gamma , d_\Al)\to (\Hyp^2, \dH_{\Hyp^2})$ (recall Theorem \ref{thm:quasi-isometry-cocompact-lattices}).

\subsubsection{Cutting sequence}

Now consider any lift of our geodesic ray $\tilde{x}\colon [0,\infty)\to \Hyp^2$ such that $\tilde{x}(0)\in \mathring{D}$, and recall that $\tilde{x}$ avoids the orbits of the vertices $\Gamma \cdot P$.
It intersects a sequence of fundamental domains $\gamma_0 \cdot D, \gamma_1 \cdot D, \dots$ with $\gamma_0=\Id$ and $\gamma_n\in \Gamma$ such that $X_n=\gamma_n^{-1}\gamma_{n+1} \in \Al$, giving rize to a sequence in the Caley graph $(X_n) \in \Al^\N$ called its \demph{cutting sequence}.
The sequence $(\gamma_n)\in \Gamma^\N$ is a quasi-geodesic ray in $(\Gamma, d_{\Al})$.

\subsection{Simple geodesics have long-repetitions}
\label{subsec:simple-long-repetitions}

\subsubsection{Factor complexity of sequences associated to simple geodesics}

For a sequence $X\in \Al$, its \demph{factor complexity} is the function $\fac_X \colon \N\to \N$ defined so that $\fac_X(n)$ counts the number of distinct subwords of length $n$:
\begin{equation*}
    \fac_X(n)=\Card \{(X_k,\ldots , X_{k+n-1}) \in \Al^n \colon k\in \N\}.
\end{equation*}
The factor complexity of a sequence $X\in \Al^\N$ is \demph{at most linear} when there exists $C\in \R_{>0}$ such that for all $n\in \N$ we have
$\fac_X(n)\leq C(n+1)$. 
As mentioned in the introduction, it is known that simple geodesics yield sequences with whose complexity is at most linear \cite{Lopez-Narbel_Lamination-languages_2013, Lopez-Narbel_non-orientable-lamination_2015}; but since our context and encoding is slightly different, we will give a proof of the following.

\begin{theorem}[simple geodesic rays have cutting sequence with at most linear complexity]
\label{thm:simple-geodesic-subaffine-complexity}
Let $\tilde{x} \colon [0, \infty)\to \Hyp^2$ be a geodesic ray with $\tilde{x}(0)\in D$ that avoids the vertex orbits $\Gamma\cdot P$, and denote $X\in \Al^\N$ its cutting sequence.  
If its projection on the surface $x\colon [0,\infty)\to \Sigma$ is simple, then its cutting sequence $X\in \Al^\N$ has at most linear factor complexity.
\end{theorem}
\begin{proof}
Before proving this theorem, it is convenient to introduce a notion from the theory of languages. A subword $W\in \Al^n$ of $X$ is called \demph{right-special} when there is more than one way to extend it to the right as a subword of length $n+1$, namely when there  exist distinct letters $\alpha_i\neq \alpha_j$ of the alphabet $\Al$ such that both $W\alpha_i, W\alpha_j \in \Al^{n+1}$ are subwords of the sequence $X$. 
Let $\operatorname{RS}_n(X)$ be the number of right-special words of length $n$ in $X$.
Since a right-special subword has at most $\Card \Al$ right-extensions, and all other subwords have a unique extension, we have for all $n\in \N$ that
$\fac_X(n+1)\leq \operatorname{RS}_n(X)\cdot \Card \Al+\fac_X(n)$.
Thus if $\operatorname{RS}(X)$ is bounded:
\begin{equation}
    \label{eq:rs_n(X)<=B}
    \tag{$\operatorname{RS}(X)\le B$}
    \exists B\in \N, \quad \forall n\in \N \quad \colon \quad
    \operatorname{rs}_n(X)\le B
\end{equation}
then for all $n\in \N$ we have
$\fac_X(n+1)\leq B\cdot \Card \Al+\fac_X(n)$ hence $\fac_X(n)\leq B\Card(\Al) n+1$, so \eqref{eq:rs_n(X)<=B} implies at most linear complexity. Actually, Cassaigne proved the converse in \cite[Theorem 4.9.3]{Cassaigne_complexite-facteurs-speciaux_1997}, so \eqref{eq:rs_n(X)<=B} characterizes at most linear complexity.

Henceforth, we shall show \eqref{eq:rs_n(X)<=B} in our setting by constructing an injective function $\psi$ from the set of right-special subwords of length $n$ to the set of pairs of edges $(Q_i,Q_j)$ of the fundamental domain $D$ as follows. 
Consider a right-special subword $\alpha_{i_1}\dots \alpha_{i_n}$: it can be extended in several ways as a subword $\alpha_{i_1}\dots \alpha_{i_n} \alpha_j$, and we may consider the index $j$ such that starting from $\alpha_{i_n}^{-1}Q_{i_n}=Q_{\sigma(i_n)}$ and turning clockwize we encounter the edge $\alpha_j(Q_\sigma(i_n))$ first.
We now put $\psi(\alpha_{i_1}\dots \alpha_{i_n})=(Q_{\sigma(i_n)},Q_j)$.

\begin{figure}[h]
    \centering
    \includegraphics[width=1\linewidth]{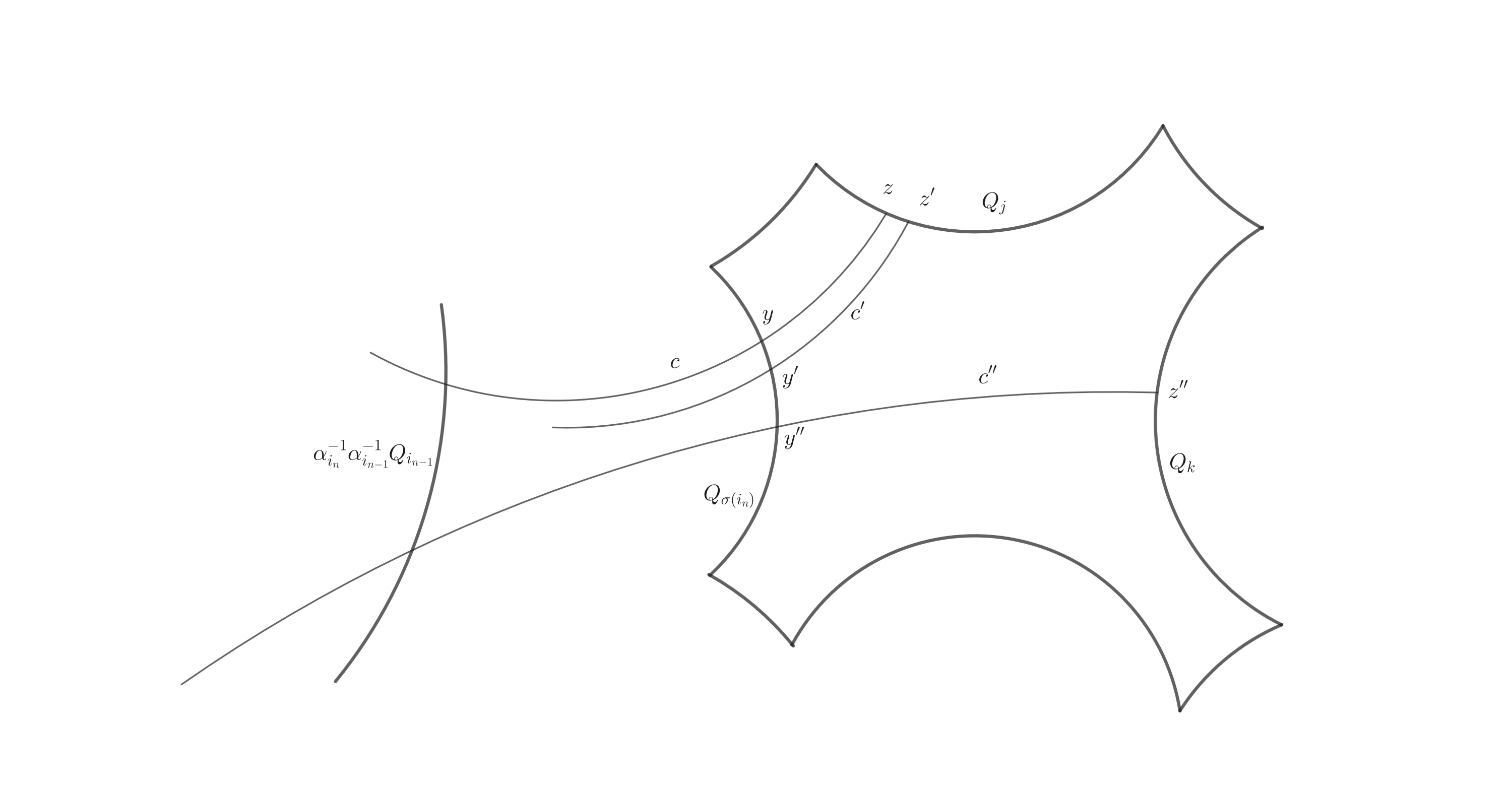}    
    \caption{Injectivity of the function $\psi$}
    \label{fig:injectivity}
\end{figure}
Let us show that $\psi$ is injective (see figure \ref{fig:injectivity}). 
Let $W=\alpha_{i_1}\dots \alpha_{i_n}$ and $W'=\alpha_{i'_1}\dots \alpha_{i'_n}$ be two right-special words of length $n\in \N$, such that $\psi(W)=\psi(W')$. The first coordinate of $\psi$ tells us that $i_n=i_n'$, and we must show that for all other indices $k<n$ we also have $i_k=i_k'$. 
The second coordinate says that $W$ can be extended as $\alpha_{i_1}\dots \alpha_{i_n} \alpha_j$, so there is a geodesic segment $c$ in $\Gamma \cdot \tilde{x}$ ending at $Q_j$ and meeting $Q_{\sigma(t_n)}=\alpha_{t_n}^{-1}Q_{t_{n}}$, $\alpha_{t_n}^{-1}\alpha_{t_{n-1}}^{-1}Q_{i_{n-1}}, \cdots$ in this order when moving backwards along the geodesic. Similarly, since $W'$ can also be extended by the letter $\alpha_j$, there is a geodesic segment $c'$ in $\Gamma\cdot \tilde{x}$ ending at $Q_j$ and meeting $\alpha_{i_n'}^{-1}Q_{i_{n}'}$, $\alpha_{i_n'}^{-1}\alpha_{i_{n-1}'}^{-1}Q_{i_{n-1}'}, \cdots$.

Let $y,y'$ be the intersection of $c,c'$ with $Q_{\sigma(i_n)}$, and $z,z'$ their intersection with $Q_j$. By assumption, $c$ and $c'$ do not intersect, so when turning clockwise, we must meet either $(y',y,z,z')$ or $(y,y',z',z)$ in this order. Up to exchanging $W$ and $W'$, we may assume that the first case holds, as in the picture. 

Since $W$ is right-special, by definition it also has another extension as $\alpha_{i_1}\dots \alpha_{i_n} \alpha_{k}$ where $k>j$ in the circular order where $Q_{\sigma(i_n)}$ is the reference point. Let $c''$ be a geodesic segment in $\Gamma \cdot \tilde{x}$ ending at $Q_k$, and meeting $Q_{\sigma(i_n)}$, $\alpha_{i_n}^{-1}Q_{i_{n}}$, $\alpha_{i_n}^{-1}\alpha_{i_{n-1}}^{-1}Q_{i_{n-1}}, \cdots$ in this order when reversing the time. Let $y'',z''$ be its intersection with $\alpha_{i_n}^{-1}Q_{i_{n}}$, $Q_k$ respectively. Again, since none of the geodesic segments $c,c',c''$ intersect, the clockwize circular order of the points is $(y'',y',y,z,z',z'')$.

We claim that this picture forces $i_{n-1}=i'_{n-1}$. Indeed, going backward in time, $c$ and $c''$ both exit the fundamental domain $\alpha_{i_n}^{-1}D$ by the side $\alpha_{i_n}^{-1}Q_{\sigma(i_{n-1}})$; since the geodesic segment $c'$ is trapped between those two, it can only exit by the same side. Thus $i_{n-1}=i'_{n-1}$. Since $c$ and $c''$ share the same past, we may repeat the same reasoning to prove that $i_{n-2}=i'_{n-2}$, and so on.

Therefore, the number of right-special words of length $n$ is bounded by $(4g)^2$, so the factor complexity of our cutting sequence is at most linear.
\end{proof}

\subsubsection{Linear $\liminf$ complexity implies long-repetitions}

The last ingredient for Theorem \ref{Intro_thm:transcendence-geodesics-arithmetic-cocompact-Fuschsian} is the following lemma, obtained in \cite[Proof of Theorem 3]{Adamczewski-Bugeaud_dynamics-beta-shifts-diophantine-approximation_2007} and \cite[§4]{Bugeaud_Automatic-continued-fractions-transcendental-quadratic_2013}.

\begin{lemma}[linear $\liminf$ complexity implies long-repetitions]
    \label{lem:linear-liminf-complexity-long-repetitions}
    If $X\in \Al^\N$ satisfies $$\liminf \tfrac{1}{n}\fac_n(X) = \kappa < \infty$$ then $X$ has $\varepsilon$-long-repetitions for all $\varepsilon \le 1/\kappa$.
\end{lemma}

Theorem \ref{Intro_thm:transcendence-geodesics-arithmetic-cocompact-Fuschsian} follows from the combination of Theorem \ref{thm:simple-geodesic-subaffine-complexity}, Lemma \ref{lem:linear-liminf-complexity-long-repetitions} and Theorem \ref{thm:transcendence-quasi-geodesics-long-repetitions-arithmetic-cocompact-Fuschsian}.

\subsection{Quasi-geodesics with long-repetitions of bounded trace}
\label{subsec:paper-folding}

The following cautionary examples shows that in free groups and surface groups, there are quasi-geodesics with long-repetitions (and even subaffine complexity)  for which the translation lengths of the "stammering-prefixes" are bounded infinitely often.

\begin{example}[translation length may be bounded infinitely often]
    \label{eg:paper-folding_F2}
    Consider a free group $\Gamma$ on two generators $\Al=\{A^{\pm1},B^{\pm1}\}$ and denote $\tau_\Al\colon \Gamma\to \N$ the translation length for the action on its Cayley graph, defined on $W\in \Gamma$ by $\tau_\Al(W)= \min\{d_\Al(o,W\cdot o)\colon o\in \gamma\}$.
    
    We may use a "paper folding" procedure to construct (uncountably many) sequences $X\in \Al^\N$ with long-repetitions, but such that there is an increasing sequence of times $t\in \N$ at which the prefix $X_{[0,t)})$ has translation length $\tau_{\Al}(X_{[0,t)}) = 1$.
    
    For a sequence $\sigma\in \{\pm 1\}^\N$, define the sequence $W_n\in \{A,B\}^\star$ by $W_0=B$ and $W_{n+1} = W_{n} A^{\sigma_n} W_n^{-1}$.
    For instance $W_1 = BA^{\sigma_0}B^{-1}$, $W_2 = BA^{\sigma_0}B^{-1}A^{\sigma_1}BA^{-\sigma_0}B^{-1}$, and so on. 
    Since $\len(W_{n+1})=2\len(W_n)+1$ increases to infinity, and $W_n$ is a prefix of $W_{n+1}$, the sequence $(W_n)$ has a limit $W_\infty\in \{A,B\}^\N$. Since the $W_n$ are reduced word in the free group,
    this yields (after reparameterization of indices) a geodesic in $\operatorname{Cay}(\Gamma,\Al)$.
    By \cite{Allouche_factors-paperfolding_1992}, such a paperfolding sequence $W_\infty$ has linear factor complexity, hence has long-repetitions (by Lemma \ref{lem:linear-liminf-complexity-long-repetitions}).

    Finally, note that for all $n\in \N$, the prefix $W_{n+1}$ is conjugate to $A^{\sigma_{n}}$ hence $\tau_{\Al}(W_{n+1})=\tau_{\Al}(A)$.
\end{example}

\begin{example}[translation length may be bounded infinitely often in surface groups]
    \label{eg:paper-folding_pi_1_Sigma}
    Now consider a cocompact lattice $\Gamma\subset \PSL_2(\R)$ and denote $\ell \colon \Gamma\to \R_{\ge 0}$ the translation length for its action on $\Hyp^2$, defined on $W\in \Gamma$ by $\ell(W)= \inf\{\dH(o,W\cdot o)\colon o\in \Hyp^2\}$.
    
    We obtain many copies of the previous example as follows: for every hyperbolic $\alpha\in \Gamma$ there is an infinite countable set of hyperbolic $\beta\in \Gamma$ such that the subgroup generated by $\alpha,\beta$ is free, and its elements have translation length on $\Hyp^2$ bounded by a function of their translation length on the Cayley graph of the free group generated by $\alpha,\beta$.
\end{example}

\bibliographystyle{alpha}
\bibliography{biblio}

\end{document}